\documentclass[11pt,a4paper]{article}
\usepackage[T1]{fontenc}
\ifdefined\XeTeXversion\else\usepackage[utf8]{inputenc}\fi
\usepackage[left=29mm,right=29mm,top=29mm,bottom=30mm,
  headheight=15pt,headsep=16pt,footskip=26pt]{geometry}
\usepackage{amsmath,amssymb,amsthm,array}
\usepackage{mathptmx}
\usepackage{microtype}
\usepackage{fancyhdr}
\usepackage[hidelinks,bookmarksnumbered=true,
  pdftitle={Chasman's conjecture on the harmonic mean of free plate eigenvalues},
  pdfauthor={Dongming Fan and Qi Liu},
  pdfsubject={Spectral stability for a free plate under tension},
  pdfkeywords={Free plate eigenvalues, harmonic mean, spectral stability,
    James constant, von Neumann--Jordan constant, Lorentz sequence space}]{hyperref}
\newcommand{\arxiv}[1]{\href{https://arxiv.org/abs/#1}{arXiv:#1}}
\newcommand{\DOI}[1]{\href{https://doi.org/#1}{\mbox{doi:#1}}}
\theoremstyle{plain}
\newtheorem{theorem}{Theorem}[section]
\newtheorem{lemma}[theorem]{Lemma}
\newtheorem{corollary}[theorem]{Corollary}
\newtheorem{proposition}[theorem]{Proposition}
\theoremstyle{definition}
\newtheorem{example}[theorem]{Example}
\theoremstyle{remark}
\newtheorem*{commonremark}{Remark}
\theoremstyle{plain}
\numberwithin{equation}{section}
\DeclareMathOperator{\plateTrace}{tr}
\newcommand{\RR}{\mathbb{R}}
\newcommand{\asym}{\mathcal{A}}
\newcommand{\deficit}{\mathcal{D}}
\newcommand{\energy}{\mathcal{E}}
\newcommand{\plateMeasure}{\,\mathrm{d}x}
\newcommand{\Rball}{B_R}
\newcommand{\matIdentity}{I}
\newcommand{\matTranspose}{^{\top}}

\newcommand{\CN}{C_{\mathrm{NJ}}}
\newcommand{\geom}{\chi}
\newcommand{\loss}{\mathcal{L}}
\newcommand{\Ibody}{\Sigma}
\newcommand{\plateD}{\mathcal{D}}
\newcommand{\plateA}{\mathcal{A}}

\title{Chasman's conjecture on the harmonic mean\\[2pt]
       of free plate eigenvalues}
\author{Dongming Fan \enspace and \enspace Qi Liu\textsuperscript{*}}
\date{}
\newcommand{\contactemail}{liuq67@aqnu.edu.cn}
\makeatletter
\renewcommand{\maketitle}{%
  \thispagestyle{empty}%
  \begingroup
  \setlength{\parindent}{0pt}\setlength{\parskip}{0pt}%
  \centering
  \hrule height 1.5pt\relax\vspace{11pt}%
  {\LARGE\bfseries\@title\par}%
  \vspace{11pt}\hrule height .45pt\relax\vspace{16pt}%
  {\large\@author\par}%
  \vspace{6pt}%
  {\normalsize School of Mathematics and Statistics, Anqing Normal University\\
  Anqing, Anhui 246133, China\par}%
  \vspace{5pt}%
  {\small\textsuperscript{*}Corresponding author\quad
  \href{mailto:\contactemail}{\contactemail}\par}%
  \endgroup}
\makeatother

\begin{document}
\vspace*{18pt}
\maketitle
\vspace{19pt}

\begin{abstract}
\fontsize{11.7}{15.5}\selectfont
We prove Chasman's conjecture [\emph{Comm. Math. Phys.} \textbf{303}
(2011), 421--449] that the ball maximises the harmonic mean of the
first \(n\) positive free plate eigenvalues at fixed volume.
Let \(\Omega\subset\RR^n\), \(n\ge2\), be a bounded connected Lipschitz
domain and let \(\Rball\) be a ball of the same volume. For zero Poisson
ratio and every tension \(\tau>0\), the eigenvalues satisfy
\[
 \deficit_\tau(\Omega)
 :=\lambda_1(\Rball;\tau)\sum_{j=1}^n\frac{1}{\lambda_j(\Omega;\tau)}-n
 \ge \frac15\,\asym(\Omega)^2,
\]
where \(\asym(\Omega)\) is the Fraenkel asymmetry. Equality holds
precisely for balls, and the exponent \(2\) is optimal.

The eigenvalues of the centred inertia matrix of \(\Omega\) serve
as weights of a Lorentz sequence space \(E_\Omega\). Let \(J\) and
\(\CN\) denote the James and von Neumann--Jordan constants, respectively.
For either choice
\[
 \geom(\Omega)=\frac{J(E_\Omega)^2}{2}
 \qquad\text{or}\qquad
 \geom(\Omega)=\CN(E_\Omega),
\]
we obtain the sharp asymptotic identity
\[
 \lim_{\tau\downarrow0}
 \inf_{\substack{|\Omega|=|\Rball|\\ \geom(\Omega)>1}}
 \frac{\deficit_\tau(\Omega)}{(\geom(\Omega)-1)^2}
 =\frac{2(n-1)}{n}.
\]
For each prescribed value of \(\geom\), we compute the limiting minimum
and characterise all minimisers. For \(n\ge4\), the number of long axes
of the minimising ellipsoid changes at a unique threshold.


\end{abstract}
\clearpage

\section{Introduction}\label{sec:intro}

A free plate under tension has a constant mode of eigenvalue zero. Its first
positive eigenvalue is called the fundamental tone. Chasman \cite{ChasmanIso}
proved that the ball maximises this eigenvalue at fixed volume. On a ball in
\(\RR^n\), the fundamental tone occurs at least \(n\) times. Deforming the ball can split this multiple eigenvalue. A bound on the
smallest eigenvalue in the group gives little information about the others. In the final section
of \cite{ChasmanIso}, Chasman asked whether the ball also maximises the
harmonic mean of the entire group. We give an affirmative answer and
estimate the deficit in terms of the distance from a ball.

Let \(\Omega\subset\RR^n\), \(n\ge 2\), be a bounded connected Lipschitz
domain. For a fixed tension \(\tau>0\) and Poisson ratio zero, the plate
energy is given by the symmetric form
\begin{equation}\label{eq:energy}
 \energy_{\Omega,\tau}(u,v)
 =\int_\Omega \bigl(D^2u:D^2v+\tau\nabla u\cdot\nabla v\bigr)\plateMeasure,
 \qquad u,v\in H^2(\Omega),
\end{equation}
where \(P:Q=\sum_{i,j}P_{ij}Q_{ij}\). The eigenvalue problem is to find
\(u\ne 0\) in \(H^2(\Omega)\) such that
\[
 \energy_{\Omega,\tau}(u,v)=\lambda\int_\Omega uv\plateMeasure
 \qquad\text{for all }v\in H^2(\Omega).
\]
On a smooth domain this gives \(\Delta^2u-\tau\Delta u=\lambda u\)
with the natural free boundary conditions. The form norm obtained by
adding the squared \(L^2\) norm is equivalent to the \(H^2\) norm.
Compactness of the embedding into \(L^2(\Omega)\) gives a discrete
spectrum. Since \(\tau>0\) and \(\Omega\) is connected, only constants
have zero energy. Counting multiplicities, we write
\[
 0=\lambda_0(\Omega;\tau)<\lambda_1(\Omega;\tau)
 \le\lambda_2(\Omega;\tau)\le\cdots .
\]
We denote by \(\Rball\) the ball of radius \(R\) centred at the origin
with \(|\Rball|=|\Omega|\). Both plates are subject to the same tension.

\begin{theorem}\label{thm:chasman}
For every bounded connected Lipschitz domain \(\Omega\subset\RR^n\),
\(n\ge 2\), and every \(\tau>0\),
\begin{equation}\label{eq:chasman}
 \sum_{j=1}^n\frac{1}{\lambda_j(\Omega;\tau)}
 \ \ge\ \frac{n}{\lambda_1(\Rball;\tau)} .
\end{equation}
Equality holds if and only if \(\Omega\) is a translate of \(\Rball\).
\end{theorem}

The question has its origins in the free membrane problem. Szeg\H{o}
\cite{Szego} proved that the disk maximises the first positive Neumann
eigenvalue among simply connected planar domains of given area. His
argument also gives the harmonic mean inequality for the first two
positive eigenvalues. Weinberger \cite{Weinberger} obtained the
fundamental tone inequality in all dimensions by transplanting the first
modes of a ball. For the Neumann Laplacian, Ashbaugh and Benguria
\cite{AB} proposed the corresponding \(n\)-term reciprocal inequality.
Xia and Wang \cite{XW} obtained the estimate for the first \(n-1\) terms.
He, Li and Tang \cite{HLT} proved the full inequality by comparing
the mass and energy matrices of the transplanted modes.
Li and Wang \cite{LW} then proved that the Neumann reciprocal-sum
deficit controls the square of the Fraenkel asymmetry and the squared
displacements of the first \(n\) positive eigenvalues after normalisation.

For the fourth-order problem, Chasman identified the fundamental modes
on a ball \cite{ChasmanModes} and adapted Weinberger's argument to
the form \eqref{eq:energy} in \cite{ChasmanIso}. The difficulty lies in
the Hessian term. Its contribution to the energy of a single mode depends
on the angular variable. Summing the energies over all \(n\) modes
removes this dependence and gives a scalar radial expression, which
suffices to estimate the fundamental tone. The conjecture in
\cite[Section~11]{ChasmanIso} requires control of the interaction of
the modes after transplantation.

Deng and Du \cite[Theorem~3.1]{DD} obtained the free plate bound
\[
 \frac{1}{n-1}\sum_{j=1}^{n-1}\frac{1}{\lambda_j(\Omega;\tau)}
 \ \ge\ \frac{1}{\lambda_1(\Rball;\tau)} .
\]
The distinction between \(n-1\) and \(n\) matters here. Adding the
smallest reciprocal cannot increase the average, so an estimate for the first
\(n-1\) terms leaves the last step open. In dimension two, for example,
the earlier bound controls the fundamental tone alone, whereas
\eqref{eq:chasman} couples the first two positive eigenvalues.

We now turn to stability. Write \(\Omega\triangle U\) for the symmetric
difference of two sets and define the Fraenkel asymmetry by
\begin{equation}\label{eq:asymmetry}
 \asym(\Omega)=\inf_{y\in\RR^n}
          \frac{|\Omega\triangle(y+\Rball)|}{|\Omega|}.
\end{equation}
Buoso, Chasman and Provenzano \cite{BCP} proved a quantitative form
of the fundamental tone inequality and showed that the quadratic
power of the asymmetry is optimal. For a sum of reciprocals it is
convenient to use the dimensionless deficit
\begin{equation}\label{eq:deficit}
 \deficit_\tau(\Omega)=
 \lambda_1(\Rball;\tau)\sum_{j=1}^n\frac{1}{\lambda_j(\Omega;\tau)}-n .
\end{equation}
By ordering, \(\deficit_\tau(\Omega)\le
n\bigl(\lambda_1(\Rball;\tau)/\lambda_1(\Omega;\tau)-1\bigr)\).
This upper bound will be useful for sharpness. A lower bound for
\(\deficit_\tau\) requires information from the whole trial space.

\begin{theorem}\label{thm:stability}
Under the assumptions of Theorem~\ref{thm:chasman},
\begin{equation}\label{eq:stability}
 \deficit_\tau(\Omega)\ \ge\ \frac{1}{5}\,\asym(\Omega)^2 .
\end{equation}
Equality holds precisely on balls. If \(n\ge3\), the coefficient
\(1/5\) may be replaced by \(837/2000\).
For each fixed dimension, volume and positive tension, no exponent
\(p\in(0,2)\) can replace \(2\) in \eqref{eq:stability} with a positive
constant valid for all smooth connected domains of that volume.
\end{theorem}

The coefficient in \eqref{eq:stability} is independent of the dimension,
volume and tension. We do not claim that it is optimal. The normalisation
in \eqref{eq:deficit} uses the sum of the reciprocals. The corresponding
estimate for averages follows immediately.

\begin{corollary}\label{cor:short}
For \(1\le m\le n\), under the same assumptions,
\begin{equation}\label{eq:short}
 \frac{\lambda_1(\Rball;\tau)}{m}
 \sum_{j=1}^{m}\frac{1}{\lambda_j(\Omega;\tau)}
 \ \ge\ 1+\frac{\asym(\Omega)^2}{5n}.
\end{equation}
\end{corollary}

In particular, if \(H_n(\Omega;\tau)\) denotes the harmonic mean of
the first \(n\) positive eigenvalues, the case \(m=n\) reads
\[
 H_n(\Omega;\tau)
 =\frac{n}{\displaystyle\sum_{j=1}^{n}\lambda_j(\Omega;\tau)^{-1}}
 \ \le\ \frac{\lambda_1(\Rball;\tau)}{1+\asym(\Omega)^2/(5n)} .
\]

Our argument uses the matrix comparison of He, Li and Tang
\cite[Sections~2 and~4]{HLT}. We compute the radial and tangential
coefficients of the plate energy separately. The second free boundary
condition gives a relation between the slope of the first mode at the
boundary and its departure from a linear function. This relation makes
it possible to compare both coefficients with their boundary values.
The resulting mass and energy estimates contain the same trace-free
matrix with opposite signs. A trace inequality cancels the linear
contribution of this matrix. The argument retains the mass and energy
costs on both sides of the sphere. In the plane we also average over
translations of the comparison disk.

Chasman \cite[Section~11]{ChasmanIso} was led to the conjecture by the
moment of inertia. We ask how much the reciprocal sum must increase
when the second moments of the domain are unequal. For this purpose
we use the eigenvalues of the centred inertia matrix as the weights of
a Lorentz sequence space \(E_\Omega\). The two quantities
\(J(E_\Omega)^2/2\) and \(\CN(E_\Omega)\) can differ in odd dimensions
(Proposition~\ref{prop:agreement}). Yet prescribing either one gives
the same limiting minimum as the tension tends to zero
(Theorem~\ref{thm:minimum}). In dimensions \(n\ge4\) the number of
long axes of the minimising ellipsoid changes at a unique threshold.
The sharp quadratic coefficient \(2(n-1)/n\) for both normalisations
is given in Theorem~\ref{thm:bestpower}.

Section~\ref{sec:ball} sets up the trial space.
Section~\ref{sec:lemmas} gives the matrix estimates and
Section~\ref{sec:proofs} proves the results on harmonic means and shape
stability. Section~\ref{sec:geometry} treats the two geometric constraints.

\section{The ball and the trial space}\label{sec:ball}

A dilation changes the two terms in \eqref{eq:energy} by different
powers. Substitution of \(x=Ry\) in the Rayleigh quotient and the
min--max principle give
\begin{equation}\label{eq:scale}
 \lambda_j(\Omega;\tau)=R^{-4}\lambda_j(R^{-1}\Omega;R^2\tau).
\end{equation}
In particular, \(\deficit_\tau(\Omega)=
\deficit_{R^2\tau}(R^{-1}\Omega)\), and \(\asym\) is invariant under
dilations. It suffices to work with the unit ball \(B=B_1(0)\). We write \(V=|B|=|\Omega|\), denote the rescaled tension by
\(\tau\), and put \(\lambda=\lambda_1(B;\tau)\).

For \(x\ne 0\), set \(r=|x|\), \(\theta=x/r\) and \(S=\theta\theta\matTranspose\),
the orthogonal projection onto the radial direction. The matrix
\(\matIdentity-S\) projects onto the tangent space of the sphere through \(x\).
By Chasman's description of the first modes of the ball
\cite[Theorem~3]{ChasmanModes}, there is a radial factor \(\rho\),
normalised by \(\rho(1)=1\), such that
\begin{equation}\label{eq:modes}
 F_i(x)=\rho(r)\theta_i,\qquad 1\le i\le n,
\end{equation}
are eigenfunctions for \(\lambda\) on \(B\). In particular
\(\lambda_1(B;\tau)=\cdots=\lambda_n(B;\tau)\). We use the
numbering of the arXiv versions for the specific results cited from
\cite{ChasmanIso,ChasmanModes,HLT}.

For clarity, the properties of the radial factor that enter the proof are
\begin{equation}\label{eq:profile}
 \begin{gathered}
 \rho(0)=0,\qquad \rho''(0)=\rho''(1)=0,\\
 \rho'(r)>0\quad(0\le r\le 1),\qquad
 \rho^{(4)}(r)>0\quad(0<r<1).
 \end{gathered}
\end{equation}
The fourth derivative sign is established in the proof of
\cite[Lemma~14]{ChasmanIso}, and positivity of the first derivative
in the proof of \cite[Lemma~17]{ChasmanIso}. Thus
\(w=-\rho''\) is strictly concave on \([0,1]\), vanishes at its endpoints
and is positive in the interior. Consequently \(\rho\) is strictly
concave on \([0,1]\), and
\begin{equation}\label{eq:slope}
 b=\rho'(1)\in(0,1),\qquad D=1-b,\qquad
 r\le\rho(r)\le 1\quad (0\le r\le 1).
\end{equation}
We extend \(\rho\) by \(\rho(r)=br+D\) for \(r\ge 1\). This extension
is \(C^2\) at \(1\) by \eqref{eq:profile}. The map \(F=\rho(r)\theta\)
with \(F(0)=0\) is smooth near zero by the regularity of the ball modes.
In particular, \(F_i\) belongs to \(H^2\) on every bounded domain.

We will need the second free boundary condition as well. With
\(\Delta_{\mathbb S}\) denoting the Laplace--Beltrami operator on the
unit sphere, the two conditions on \(r=1\) are
\begin{equation}\label{eq:boundary}
 u_{rr}=0,\qquad
 \tau u_r-\Delta_{\mathbb S}(u_r-u)-\partial_r\Delta u=0 .
\end{equation}
These are \cite[eqs.~(3)--(4)]{ChasmanModes} at unit radius.
All boundary derivatives in \eqref{eq:boundary} are taken from inside
the ball. We use the notation
\begin{equation}\label{eq:radial}
 p=\rho',\qquad h=\frac{\rho}{r},\qquad
 q=-h'=\frac{\rho-r\rho'}{r^2},\qquad w=-\rho'' .
\end{equation}
In particular \(q(1)=D\).

To centre the trial functions, minimise over \(y\in\RR^n\) the function
\[
 \Phi(y)=\int_\Omega G(|x-y|)\plateMeasure,\qquad
 G(s)=\int_0^s\rho(t)\,\mathrm{d}t .
\]
It tends to infinity as \(|y|\to\infty\) because \(b>0\) and \(\Omega\)
is bounded. Since \(\rho(0)=0\), the radial integrand is continuously
differentiable even at \(x=y\). Hence
\(\nabla\Phi(y)=-\int_\Omega F(x-y)\plateMeasure\). Translating \(\Omega\) by
the negative of a minimiser, we may suppose that
\begin{equation}\label{eq:center}
                  \int_\Omega F(x)\plateMeasure=0 .
\end{equation}
The comparison ball remains centred at the origin. The functions
\(F_i\) are linearly independent on \(\Omega\), since for \(v\ne0\)
the function \(v\cdot F=h(r)(v\cdot x)\) vanishes only on a hyperplane.

Let \(L(x)\) be the symmetric matrix with entries
\[
 L_{ij}(x)=D^2 F_i:D^2 F_j+\tau\nabla F_i\cdot\nabla F_j .
\]
Define the mass and energy matrices, respectively, by
\begin{equation}\label{eq:matrices}
 M=\int_\Omega FF\matTranspose\plateMeasure,\qquad K=\int_\Omega L\plateMeasure,\qquad
 a=\frac1n\int_B\rho^2\plateMeasure .
\end{equation}
Linear independence gives \(M\succ0\), and \eqref{eq:center} together
with positivity of the energy on the mean-zero subspace gives \(K\succ0\).
Here \(P\succeq Q\) means that \(P-Q\) is positive semidefinite and
\(P\succ Q\) means that it is positive definite. On the ball, rotational
symmetry and the weak eigenvalue equation give
\begin{equation}\label{eq:ballmat}
 \int_B FF\matTranspose\plateMeasure=a\matIdentity,\qquad \int_B L\plateMeasure=\lambda a\matIdentity .
\end{equation}
Two elementary estimates will be useful below. We have
\begin{equation}\label{eq:ballbounds}
 \frac{V}{n+2}\le a\le\frac{V}{n},
 \qquad \lambda\le(n+2)\tau .
\end{equation}
The first follows by integrating \(r^2\le\rho^2\le1\) on \(B\).
The second is the Rayleigh bound for the coordinate function \(x_1\),
whose Hessian vanishes and whose squared \(L^2(B)\) norm is \(V/(n+2)\).

\section{Technical lemmas}\label{sec:lemmas}

We first use the boundary condition to compare the derivative and the
secant slope of \(\rho\). This step controls terms in the Hessian that
have no counterpart in the membrane problem.

\begin{lemma}\label{lem:radial}
With the notation of \eqref{eq:slope} and \eqref{eq:radial},
\begin{equation}\label{eq:balance}
 \tau b=\rho'''(1)+3(n-1)D\ \ge\ 3(n-1)D .
\end{equation}
For \(0<r\le1\) one has
\begin{align}
 q(r)&\ge rD, &
 D^2-q(r)^2&\le 2D\bigl(p(r)-b\bigr), \label{eq:qbounds}\\
 h(r)-1&\ge \tfrac{D}{2}(1-r^2), &
 1-\rho(r)^2&\ge b(1-r^2). \label{eq:massradial}
\end{align}
\end{lemma}

\begin{proof}
For \(u=\rho(r)\theta_i\), the identity
\(\Delta_{\mathbb S}\theta_i=-(n-1)\theta_i\) gives
\(\Delta u=(\rho''-(n-1)q)\theta_i\). Differentiating \(r^2q\) yields
\begin{equation}\label{eq:qder}
 (r^2q)'=rw,\qquad q'(1)=-2D .
\end{equation}
At \(r=1\) the spherical term \(-\Delta_{\mathbb S}(u_r-u)\)
equals \(-(n-1)D\theta_i\), and
\(\partial_r\Delta u=(\rho'''(1)+2(n-1)D)\theta_i\).
Substitution into \eqref{eq:boundary} proves the identity in
\eqref{eq:balance}. The interior derivative \(\rho'''(1)\) is
nonnegative since \(\rho''<0\) on \((0,1)\) and \(\rho''(1)=0\).

As \(r^2q(r)\to0\) at zero, \eqref{eq:qder} and concavity of \(w\)
give
\[
 q(r)=\int_0^1 t w(rt)\,\mathrm{d}t
 \ \ge\ r\int_0^1 t w(t)\,\mathrm{d}t=rD .
\]
Here we used \(w(0)=0\). Moreover,
\[
 D-q(r)\le D-r^2q(r)
   =\int_r^1 t w(t)\,\mathrm{d}t
   \le\int_r^1 w(t)\,\mathrm{d}t=p(r)-b .
\]
Since \(D^2-q^2=2D(D-q)-(D-q)^2\), this proves \eqref{eq:qbounds}
even where \(q>D\). Integrating \(-h'=q\) gives the first part of
\eqref{eq:massradial}. For the other part, use \(\rho(t)\ge t\) and
\(p(t)\ge b\) to obtain
\[
 1-\rho(r)^2=2\int_r^1 \rho(t)p(t)\,\mathrm{d}t
 \ \ge\ 2b\int_r^1 t\,\mathrm{d}t=b(1-r^2). \qedhere
\]
\end{proof}

The next lemma gives a comparison in each direction. In particular,
it retains a positive tangential contribution on the part of the ball
missing from \(\Omega\).

\begin{lemma}\label{lem:directions}
For \(r>0\) the energy matrix density has the decomposition
\begin{equation}\label{eq:direction}
 \begin{aligned}
 L(x)&=A(r)S+T(r)(\matIdentity-S),\\
 A(r)&=w^2+(n-1)q^2+\tau p^2,\qquad
 T(r)=2q^2+\tau h^2 .
 \end{aligned}
\end{equation}
Put \(d=T(1)-A(1)\) and \(L_0(x)=T(1)\matIdentity-dS(x)\). Then
\begin{equation}\label{eq:dgap}
                 \tau D\le d\le T(1)
\end{equation}
and
\begin{equation}\label{eq:directionbound}
 \begin{aligned}
 L(x)-L_0(x)&\succeq \tau D^2(1-r^2)(\matIdentity-S) && (0<r\le1),\\
 L(x)-L_0(x)&\preceq 0 && (r\ge1).
 \end{aligned}
\end{equation}
\end{lemma}

\begin{proof}
For any \(v\in\RR^n\), write \(v=c\theta+v_T\), where
\(c=v\cdot\theta\) and \(v_T\perp\theta\). Differentiating
\(v\cdot F=h(r)(v\cdot x)\) gives
\begin{align*}
 \nabla(v\cdot F)&=cp\theta+hv_T,\\
 D^2(v\cdot F)&=c\rho''S-cq(\matIdentity-S)
               -q(\theta v_T\matTranspose+v_T\theta\matTranspose).
\end{align*}
The three matrices in the second line are pairwise orthogonal in the
Frobenius inner product. In particular,
\(\lvert\theta v_T\matTranspose+v_T\theta\matTranspose\rvert^2=2|v_T|^2\).
Thus \(v\matTranspose L(x)v=A(r)c^2+T(r)|v_T|^2\), proving
\eqref{eq:direction}. At \(r=1\),
\[
 A(1)=(n-1)D^2+\tau b^2,\qquad T(1)=2D^2+\tau .
\]
It follows from \eqref{eq:balance} that
\[
 d=\tau D+D\bigl(\tau b-(n-3)D\bigr)\ge\tau D .
\]
Since \(A(1)\ge0\), this proves \eqref{eq:dgap}.

Inside the ball \(p\ge b\). By \eqref{eq:qbounds} and
\eqref{eq:balance},
\[
 A(r)-A(1)
 \ge w^2+2\bigl(\tau b-(n-1)D\bigr)(p-b)\ge0 .
\]
For the tangential coefficient we use \(q\ge rD\) and
\(h^2-1\ge2(h-1)\) together with \eqref{eq:massradial}. They yield
\begin{equation}\label{eq:tangent}
 T(r)-T(1)\ge D(\tau-2D)(1-r^2)
           \ge \tau D^2(1-r^2).
\end{equation}
Indeed, \(\tau b\ge2D\) and \(1-b=D\). For \(r\ge1\), the linear
extension gives \(w=0\), \(p=b\), \(q=D/r^2\) and \(h=b+D/r\).
Hence \(A(r)\le A(1)\) and \(T(r)\le T(1)\). These estimates give
\eqref{eq:directionbound}.
\end{proof}

For the integral estimates write $s=|x|$, $P=S(x)$ and
$\plateD=\deficit_\tau(\Omega)$, $\plateA=\asym(\Omega)$. Let
$G=B\setminus\Omega$, $O=\Omega\setminus B$, $\delta=|G|/V=|O|/V\ge\plateA/2$.
Since $\int_B P\plateMeasure=(V/n)I$ and $\rho$ is increasing, we have
\begin{equation}\label{eq:hcomp}
\begin{aligned}
 Z=\int_\Omega P\plateMeasure-\frac Vn I,\qquad \plateTrace Z=0,\\
 H=M-aI-Z
   =\int_{\Omega\triangle B}|\rho^2-1|P\plateMeasure\succeq0.
\end{aligned}
\end{equation}
Both $\int_\Omega P\plateMeasure\succeq0$ and $\int_G P\plateMeasure\preceq\delta V I$ give $Z\succeq-\min(\delta,1/n)VI$. Put $L_b=1-2b/[3(n-1)]$. In the proof of \eqref{eq:tangent} we can retain $(h-1)^2$.
Indeed $2D/\tau\le 2b/[3(n-1)]$ and hence, for $s<1$,
\[
 T(s)-T(1)\ge\tau D\left[L_b(1-s^2)+D(1-s^2)^2/4\right].
\]
Outside, convexity gives
$(b+D/s)^2\le b+D/s^2$. Hence
\begin{equation}\label{W}
\begin{gathered}
 K\preceq\lambda a I-dZ-\tau D\int_{\Omega\triangle B} \omega(I-P)\plateMeasure,\\
 \omega(s)=\begin{cases}
 L_b(1-s^2)+D(1-s^2)^2/4 & s<1,\\
 1-s^{-2}&s\ge1 .
 \end{cases}\end{gathered}
\end{equation}
Indeed, $T(1)-T\ge\tau D \omega$ on $O$, while $A$ satisfies the
one-sided bounds proved in Lemma~\ref{lem:directions}. Subtracting the
ball integral of $L$, the constant terms in $L_0$ cancel because $|G|=|O|$.

Use $t=d/\lambda$, $X=Z/a$, $Y=H/a$, $c=\tau V/(\lambda a)$.
By \eqref{eq:ballbounds} and \eqref{eq:dgap}, $t\ge D/(n+2)$.
Testing the ball equation against $x_i$ yields
\begin{equation}\label{m}
 m=\frac1n\int_B\rho s\plateMeasure,\qquad
 \lambda m=\tau V,\quad
 \frac n{n+1}\le c=\frac ma\le1,\quad
 m\ge\frac V{n+2}\left(1+\frac D{n+4}\right).
\end{equation}
The lower estimate on $c$ uses positive correlation of $\rho,s$, the mean
$n/(n+1)$ of $s$, and $\rho\ge\rho^2$. The upper estimate uses $\rho\ge s$.
Also $m\le V/(n+1)$ since $\rho\le 1$ on $B$. The last inequality in \eqref{m} integrates $h\ge1+D(1-s^2)/2$.

From now on $p$ denotes a scalar parameter in the trace comparison.
The following argument uses the trial matrices as in
\cite[Proposition~2.2 and Corollary~2.3]{HLT} and keeps the last integral
in \eqref{W}.

\begin{lemma}\label{comparison}
For $0\le p\le(cD/V)\int_{\Omega\triangle B}\omega\plateMeasure$ with $p<1$, put
$G_p=(\sqrt{1+t}+\sqrt{1+t-p})^2$. Then
\begin{equation}\label{trace}
 \lambda\plateTrace(K^{-1}M)-n\ \ge\ \frac{\plateTrace H}{a+(d/\lambda)V\min(\delta,1/n)}
 +(n-1)p\,\frac{1-p/(ntG_p)}{1-(n-1)p/n}.
\end{equation}
\end{lemma}
\begin{proof}
Scale the last positive integral in \eqref{W}, after division by $\lambda a$,
by a number in $[0,1]$ so the resulting matrix $U$ satisfies
$0\preceq U\preceq p I$, $\plateTrace U=(n-1)p$. Then
$Q_0=I-tX-U\succeq K/(\lambda a)\succ0$. Inverse order and $M\succ0$ give
\[
 \lambda\plateTrace(K^{-1}M)-n\ge \plateTrace(Q_0^{-1}Y)
  +\frac{\plateTrace(Q_0^{-1}B_0)-n(1+t)}t,\qquad B_0=(1+t)I-U.
\]
Use the upper bound for $Q_0$ from $Z$ in the first term. In the second,
Hilbert--Schmidt Cauchy--Schwarz gives
$\plateTrace(Q_0^{-1}B_0)\ge(\plateTrace\sqrt{B_0})^2/\plateTrace Q_0$.
The chord of $u\mapsto\sqrt{1+t-u}$ on $[0,p]$ gives
$\plateTrace\sqrt{B_0}\ge\sqrt{1+t}+(n-1)\sqrt{1+t-p}$. Substituting
$\plateTrace Q_0=n-(n-1)p$ and rationalizing the difference of the square roots
proves \eqref{trace}. For $p=0$ use $U=0$.
\end{proof}

\begin{lemma}\label{improved}
Write $\ell=\lambda/\tau=V/m$. For $0\le s\le1$ one has
\begin{equation}\label{eq:upperprofile}
 \rho(s)\le 1-(1-s)^3,\qquad
 c\ge \frac{2}{\ell-(n-1)-b^2}.
\end{equation}
\end{lemma}
\begin{proof}
By \eqref{eq:qder}, $u w(u)/D$ integrates to one on $[0,1]$.
Its ratio to the probability density $6u(1-u)$ is increasing, by
concavity of $w$ and $w(1)=0$. The difference of these densities
changes sign from negative to positive. Integrating the increasing
function $(1-s/u)_+$ therefore gives
\[
 1-\rho(s)=b(1-s)+\int_s^1(u-s)w(u)\,du
 \ge b(1-s)+D(1-s)^3\ge(1-s)^3.
\]
For the other inequality let $H_F=\int_B|D^2 F_i|^2\plateMeasure$ and
$G_F=\int_B|\nabla F_i|^2\plateMeasure$. Differentiate the Rayleigh quotient
of a fixed smooth continuation of the interior mode $F_i$ on $rB$
at $r=1$. On pulling back to $B$ the derivative of the test function
cancels by the weak eigenvalue equation. The factors $r^{-4},r^{-2}$
give the derivative $-(4H_F+2\tau G_F)/a$. Direct boundary
differentiation, using $\int_{\partial B}\theta_i^2\,dS=V$, gives
\[
 2\lambda a\le 4H_F+2\tau G_F
   =V[\lambda-A(1)-(n-1)T(1)]\le V[\lambda-\tau(b^2+n-1)].
\]
Since $c=\tau V/(\lambda a)$, this proves \eqref{eq:upperprofile}.
\end{proof}

\section{Proofs of the main results}\label{sec:proofs}

\begin{proof}[Proof of Theorem~\ref{thm:chasman}]
We work in the normalisation of Section~\ref{sec:ball}. Let
\(0<\eta_1\le\cdots\le\eta_n\) be the Ritz values of
\(\energy_{\Omega,\tau}\) on \(\operatorname{span}\{F_1,\ldots,F_n\}\).
The centring condition \eqref{eq:center} places this space in the
orthogonal complement of the constants. The min--max principle thus
gives \(\lambda_j(\Omega;\tau)\le\eta_j\) for \(1\le j\le n\).
In the trial basis the eigenvalue equation is \(Kv=\eta Mv\),
so \(1/\eta_j\) are the eigenvalues of \(K^{-1}M\). Consequently,
\begin{equation}\label{eq:ritz}
 \sum_{j=1}^n\frac{1}{\lambda_j(\Omega;\tau)}
 \ \ge\ \sum_{j=1}^n\frac1{\eta_j}
 =\plateTrace(K^{-1}M).
\end{equation}
Taking $p=0$ in Lemma~\ref{comparison} gives
\[
 \plateD\ge\frac{\plateTrace H}{a+tV\min(\delta,1/n)}\ge0 .
\]
Equality implies \(\plateTrace H=0\). By \eqref{eq:hcomp},
\[
 0=\int_{\Omega\triangle B}|\rho^2-1|\plateMeasure .
\]
The integrand vanishes only on the unit sphere, so
\(|\Omega\triangle B|=0\). If an interior point of one domain were
outside the other, a small ball about that point would contain a set
of positive measure in the difference. This follows at a boundary
point from the exterior cone property of Lipschitz domains. Therefore
the centred domain is \(B\). Conversely, the \(n\) independent modes
in \eqref{eq:modes} give equality on a ball. Translation and
\eqref{eq:scale} prove the assertion for arbitrary volume.
\end{proof}

For the quantitative estimates we combine \eqref{eq:ritz} with
\eqref{trace}. We next establish a stronger result in dimensions three
and higher. The averaging argument used in its proof requires a bounded
density for a coordinate of a uniformly distributed point on the unit
sphere. In the plane we will use translations distributed over a disk.

\begin{lemma}\label{lem:high}
For $n\ge3$ one has $\plateD\ge(837/2000)\plateA^2$.
\end{lemma}
\begin{proof}
We may assume $\kappa=\plateA/2>0$. In this proof write
$\int_*v=V^{-1}\int_{G\cup O}v\plateMeasure$ and set
\[
 y=|\rho^2-1|,\qquad
 z=\begin{cases}1-s^2&s<1,\\1-s^{-2}&s>1,\end{cases}
 \qquad \epsilon=\frac2{3(n-1)}.
\]
Then $y\ge bz$ everywhere and $y\le z$ inside the ball. On the outside
we used $2(s-1)\ge 1-s^{-2}$. Replace $D\omega$ in \eqref{W} by
\[
 e=\begin{cases}
 (z-y)/s^2-\epsilon bD z&s<1,\\
 Dz&s>1.
 \end{cases}
\]
Indeed, inside $B$, $q\ge sD$ and $\tau b\ge3(n-1)D$ give
$T-T(1)\ge\tau(h^2-1)-2D^2z\ge\tau e$, where $e\ge0$ follows from
$h-1\ge Dz/2$. The exterior bound follows from \eqref{W}.

Put
\[
 L_*=\frac{n+1}{1-6/((n+2)(n+3)(n+4))},\qquad
 c_0=\begin{cases}0.81&n=3,\\0.82&n=4,\\
 n/(n+1)&n\ge5.\end{cases}
\]
Integration of \eqref{eq:upperprofile} and \eqref{m} gives
$L_*\le\ell\le(n+2)(n+4)/(n+5-b)$. In particular,
\[
 c\ge\frac2{3-b^2-(n+2)(1-b)/(n+5-b)}\ge c_0\qquad(n=3,4).
\]
The last inequality follows by using
$(n+5-b)^{-1}\ge(n+5)^{-1}+b(n+5)^{-2}$ and maximising the resulting
quadratic upper bound on the denominator. For $n\ge5$ use \eqref{m}.
In dimension three we also have $c\ge16/(19+5b)$.

Define
\[
 U=\frac{\ell}{(n-1)(1+c(1-b^2)/n)},\qquad
 U_0=\frac{nL_*}{(n-1)(n+c_0)}.
\]
Thus $U\ge n/(n-1)$ and $cU\ge c_0U_0$.
Since $d/\tau\le1-b^2$ for $n\ge3$, the proof of \eqref{trace},
with $e$ as above, gives
\begin{equation}\label{eq:dim-trace}
 \frac{\plateD}{n-1}\ge cU\int_*y+pF_p,\qquad
 p=\min\left\{c\int_*e,\frac{2D\kappa^2}{n-1}\right\}.
\end{equation}
In particular $p<1$. Here and below $F_p$ denotes the fraction
multiplying $(n-1)p$ on the right of \eqref{trace}.

\medskip
\noindent\textit{The trace factor.}
We claim that $F_p\ge f=1-b/3$, with the stronger choice
$f=1$ when $n=3$ and $b\le0.35$. We use
\[
 1-F_p=\frac{p}{n-(n-1)p}\left(\frac1{tG_p}-(n-1)\right).
\]
For $n\ge4$, put $\gamma=8/9$ if $n=4$ and $\gamma=2/3$
otherwise. The formula for $d$ and \eqref{eq:balance} give
$t\ge D(1+\gamma b)/(n+2)$.
Also $G_p\ge g_0$, where $g_0=3.19$ if $n=4$
and $g_0=3$ otherwise. To see this, minimise
\[
 \sqrt{1+D/(n+2)}+\sqrt{1+D/(n+2)-2D/(n-1)}
\]
at the endpoints of $[0,1]$ by concavity.
For $n\ge6$ the simpler lower bound $1+\sqrt{3/5}$ suffices. Thus
\[
 1-F_p\le\frac2{n-2}
 \left[\frac{n+2}{(n-1)g_0(1+\gamma b)}-D\right]_+\le b/3,
\]
where convexity reduces the last assertion to $b=0,1$.

For $n=3$ we have $t\ge(1-b^2)(8-b)/35$.
On $[0,0.2]$ use $t\ge0.2139$, $p\le1$, and on $[0.2,0.35]$ use
$t\ge0.1917$, $p\le0.8$. Both give $tG_p>1/2$.
For $b\ge0.35$, the bounds $t\ge D(1+b)/5$ and $p\le D\le0.65$
give $G_p\ge2.9$ by the same endpoint argument. Hence
\[
 1-F_p\le\frac{[1.725/(1+b)-2D]_+}{1+2b}\le b/3 .
\]
The last inequality follows from $0.825+b(1-b)(1-2b)>0$.

\medskip
\noindent\textit{Averaging translated balls.}
Let $\xi$ be uniform on the unit sphere. Set
\[
 f_0=\frac{2\Gamma(n/2)}{\sqrt\pi\Gamma((n-1)/2)},\quad
 H_n=\frac{n-1}{nf_0},\quad B_n=\frac{2H_n}{f_0},\quad u=H_n\kappa .
\]
Write $P_u(s)=\mathbb P(x\in B+u\xi)$, $s=|x|$, and put
\[
 R_*(s)=\frac{4u|P_u(s)-P_u(1)|}{f_0z},\qquad
 J_*=\begin{cases}1+u^2/12&n=3,\\1&n\ge4.\end{cases}
\]
The one-sided volume loss under translation of the unit ball, divided by
$V$, is at most $u/(2H_n)$ by slicing parallel to the translation, since
the ratio of the unit $(n-1)$-ball volume to $V$ is $1/(2H_n)$.
In dimension three its exact value is $3u/4-u^3/16$, by integration
of the two spherical caps. Averaging $|\Omega\setminus(B+u\xi)|/V\ge\kappa$
gives the ball loss plus $V^{-1}(\int_G P_u\plateMeasure-\int_O P_u\plateMeasure)$ as an
upper bound for $\kappa$. Subtracting $P_u(1)$ in both integrals yields
\begin{equation}\label{eq:dim-translate}
                 \int_*zR_*\ge B_n\kappa^2J_*.
\end{equation}

The density of $\xi_1$ is
$(f_0/2)(1-v^2)^{(n-3)/2}$ on $(-1,1)$.
The threshold in the definition of $P_u$ is
$(s^2+u^2-1)/(2su)$. Subtracting its value $u/2$
at $s=1$ gives, for $|s-1|\le u$,
\[
 R_*(s)\le
 \begin{cases}
 (1-u^2/(1+s))/s&s<1,\\
 s(1-u^2/(1+s))&s>1 .
 \end{cases}
\]
Beyond these intervals the numerator is constant and $z$ increases
away from the sphere. The inside bound decreases in $s$, the outside
bound increases, and their endpoint values are at most $(2+u)/(2-u)$.
Thus
\[
 R_*\le I_*:=\frac{2+H_n}{2-H_n},\qquad R_*\le1/s\quad(s<1).
\]
Outside $B$ we have $R_*\le1.34J_*$ for $n=3$ and $R_*\le1.35$ for
$n\ge4$. Indeed $\phi(u)=(1+u)(1-u^2/(2+u))$ is increasing
on $[0,2/3]$. In dimension three $\phi(u)\le1.34J_*$
is equivalent to
$408-996u+134u^2+667u^3\ge0$.
This polynomial has value greater than $0.29$ and derivative
of absolute value less than $5$ at $0.64$, with second derivative
at least $268$ on the interval. In higher dimensions
$H_n\le0.59$ and the exterior density gives the additional
factor $\sqrt{1-u^2/4}$. Use $\phi(0.4)<1.35$ for
$u\le0.4$ and $\phi(0.59)\sqrt{0.96}<1.35$ otherwise.

\medskip
\noindent\textit{Combining the estimates.}
Put $K_n=(n-1)c_0B_n$ and $\eta=1.674/K_n$.
The following are lower bounds for $K_n,U_0$ and upper
bounds for $I_*$, obtained from the displayed formulas.
\[
\begin{array}{c|rrrrrrr}
 n&3&4&5&6&7&8&\ge9\\ \hline
 K_n&2.16&2.276&2.370&2.478&2.560&2.623&2.67\\
 U_0&1.621&1.408&1.301&1.235&1.192&1.162&1\\
 I_*&2&1.836&1.728&1.651&1.593&1.547&1.51
\end{array}
\]
For the last column we start with $n=9$ and $n=10$ and use the recurrences
\[
 \frac{H_{n+2}}{H_n}=\frac{n+1}{n+2},
 \qquad
 \frac{K_{n+2}}{K_n}=\frac{(n+1)^3}{n^2(n+3)}
 \qquad(n\ge5).
\]
Thus $K_nU_0/I_*\ge1.74$ and, for $n\ge4$,
$U_0-\epsilon/4\ge\eta I_*$. For $n\ge9$ we also use
$U_0\ge n/(n-1)$.

If the second term realises the minimum in \eqref{eq:dim-trace},
use $y\ge bz$ and \eqref{eq:dim-translate} to obtain
\[
 \plateD/\kappa^2\ge1.74b+2(1-b)(1-b/3)>1.674 .
\]
Otherwise it suffices to prove pointwise
\[
                 c(Uy+fe)\ge c_0\eta zR_*/J_* .
\]
Inside, the left side is at least
$cz[bU+D\min(U,f/s^2)-\epsilon bD]$, since $bz\le y\le z$.
If the minimum is $U$, the function
\[
 v\longmapsto
 \frac{vL_*}{(n-1)(1+v(1-b^2)/n)}-v\epsilon bD
\]
is increasing on $[c_0,1]$. Hence the assertion follows from the
constants above for $n\ge4$. For $n=3$ keep the term $b^2$ in the
denominator and use $c_0/(3+c_0)>0.21$ and
\[
 \frac{U_0}{1-0.21b^2}-bD/3
 \ge1.62-1/24>2\eta .
\]
If the minimum is $f/s^2$, use $R_*\le1/s$ and
$s\ge\sqrt{f/U}$. It suffices that
$b\sqrt{Uf}+Df-\epsilon bD\ge\eta$.
For $n=3$ this expression is at least $1-2bD/3\ge5/6$.
For $n\ge4$ it is at least
$1-(1-\sqrt{2/3})b-5bD/9\ge0.753>\eta$.

Outside, use $c(Uy+fe)\ge cz(bU+Df)$.
For $n=3$ the coefficient is at least $16/19$
by $c\ge16/(19+5b)$ when $b\le0.35$, and at least
$0.81(1+0.35/6)>16/19$ otherwise.
Now $(16/19)(8/3)>1.674(1.34)$.
For $n=4,5,\ge6$ the expression $bU+Df$ is bounded
below respectively by $1,0.99,11/12$, each exceeding
$1.35\eta$ in its range.
This completes the pointwise estimate. Integration and
\eqref{eq:dim-translate} give $\plateD\ge1.674\kappa^2$.
\end{proof}

\begin{proof}[Proof of Theorem~\ref{thm:stability}]
By scaling it suffices to take $R=1$. For $n\ge3$ the bound follows
from Lemma~\ref{lem:high}. For the plane, we may assume $\delta>0$.
Write $F_p$ for the fraction multiplying $(n-1)p$ in \eqref{trace}.
For radial costs increasing away from the sphere, the cheapest sets
$G,O$ are adjacent shells of volume $\delta V$ by comparison with
the cost at the outermost layer of each shell. In volume coordinates
$x=|s^n-1|$, each shell integral divided by $V$ becomes an integral over
$[0,\delta]$.

\paragraph{Planar profile estimates.}
Assume $n=2$. By \eqref{eq:upperprofile}, with $R_*(s)=1-(1-s)^3$, $a/V\le\int_0^1sR_*^2\,ds=117/280$.
Also $d/\tau=1-b^2+D^2/\tau\le49/48$ by \eqref{eq:balance}.
Using $1-\rho^2\ge b(1-s^2)$ inside and $\rho^2-1\ge2b(s-1)$ outside, the shell comparison gives
\[
 \frac{\plateTrace H}{bV\delta^2}
 \ge\frac12+2\int_0^1(\sqrt{1+x}-1)\,dx>0.937 .
\]
For the exterior bound use concavity of $\sqrt{1+x}-1$ to rescale $[0,\delta]$
to $[0,1]$. Since $c\le1$, the first term in \eqref{trace} is at least
$1.48 b\delta^2$, using $0.937/[(117/280)(1+49/96)]>1.48$.

By \eqref{m}, $\ell\le24/(7-b)$. Hence \eqref{eq:upperprofile} gives
$c\ge 2/(\ell-1-b^2)\ge4/5$ because
$1-7b+14b^2-2b^3>0$ on $[0,1]$ (split at $1/2$).
Also $t\ge(1-b^2)(7-b)/24$.

\paragraph{Averaging planar translations.}
Put $\kappa=\plateA/2$ and $k=\max(\kappa,\delta/2)\le\delta$.
For $0<h\le1$ and $|x|=s$ write
\[
 f_h(s)=\frac{|B(x,1)\cap B(0,h)|}{\pi h^2}.
\]
Average the missing fraction of a unit disk translated uniformly by
$y\in B(0,h)$. The missing area for the reference disk is at most $2|y|$
by slicing along the translation direction. Subtracting $f_h(1)$ inside
the two equal-volume integrals gives
\begin{equation}\label{lens}
 \kappa\le\frac{4h}{3\pi}+\frac1V\int_{\Omega\triangle B}
                          |f_h(s)-f_h(1)|\plateMeasure .
\end{equation}
On partial overlap the derivative of the intersection area is minus the
common chord length, by differentiation of the two circular segments.
Thus, a.e.,
\[
 h|f_h'(s)|=\frac2\pi\sqrt{\left[1-
  \left(\frac{s^2+h^2-1}{2sh}\right)^2\right]_+}
 \le\frac2\pi\min(1,1/s).
\]
The second bound follows by expanding $(s^2-1-h^2)^2\ge0$.
Inside, put $z=1-s^2$. Since $(1+s)(1+z/4)\ge5/4$,
$h|f_h(s)-f_h(1)|\le8(z+z^2/4)/(5\pi)$.
Outside, the same difference multiplied by $h$ is bounded by
$\min(2\log(s)/\pi,M_*)$, where $M_*=1/2-1/(3\pi)$. Indeed
\[
 h f_h(1)=h/2-\frac2{\pi h}\int_0^h u\arcsin(u/2)\,du
 \le h/2-h^2/(3\pi)\le M_* .
\]
Dividing the minimum by $1-s^{-2}$ gives at most
$M_* /(1-\exp(-\pi M_*))<0.555$ since the maximum is at the crossing.
Hence taking $h=\kappa>0$ in \eqref{lens} gives
\[
 \frac1V\left(\int_G(z+z^2/4)\plateMeasure+\int_O(1-s^{-2})\plateMeasure\right)
 \ge\frac{1-4/(3\pi)}{0.555}\,\kappa^2>\frac{41}{40}\kappa^2 .
\]
The same left side is at least $\delta^2/2$ from the inner shell alone.
Consequently it is at least $41 k^2/40$, including $\kappa=0$.

\paragraph{Finishing the planar estimate.}
For $0\le z\le1$,
$(1-2b/3)z+D z^2/4\ge(1-11b/15)(z+z^2/4)$.
Thus we may choose $p=0.82D(1-11b/15)k^2$ in \eqref{trace}.
We have $p\le0.82D$, $t\ge7D/24$, and
\[
 G_p\ge\left(\sqrt{1+7D/24}+\sqrt{1+(7/24-0.82)D}\right)^2
 \ge 0.969\cdot24/7
\]
by concavity of the sum of roots and evaluation at both endpoints.
Therefore $tG_p\ge0.969(1-b^2)(1-b/7)\ge0.969D$ and
\[
 1-F_p=\frac{p(1-tG_p)}{(2-p)tG_p}
 \le0.72(0.031+b^2+b/7).
\]
Here $0.82/(1.18\cdot0.969)<0.72$. For $k>0$ it follows that
\[
 \frac{\plateD}{k^2}\ge1.48b+0.82(1-b)(1-11b/15)(0.977-0.103b-0.72b^2)>0.801 .
\]
Indeed the product after $0.82$ is at least $0.977-1.797b$ by expansion.
Thus $\plateD\ge0.801\,\plateA^2/4$ in the plane, strictly for $\delta>0$.
For $\delta=0$ the centred domains agree as shown above.
The scaling law \eqref{eq:scale} completes the proof of the estimate.

It remains to show that the power \(2\) is optimal. Fix \(n\) and
\(\tau>0\). We use the smooth connected perturbations \(U_\varepsilon\)
of the unit ball constructed by Buoso, Chasman and Provenzano
\cite[Theorem~4.1, eqs.~(23)--(25)]{BCP}. Their \(\lambda_2\) is
our first positive eigenvalue. In our notation, as \(\varepsilon\downarrow0\),
their estimates give
\begin{equation}\label{eq:perturb}
 \begin{gathered}
 |U_\varepsilon|=V+O(\varepsilon^2),\qquad
 c\varepsilon\le\asym(U_\varepsilon)\le C\varepsilon,\\
 \lambda_1(U_\varepsilon;\tau)=\lambda+O(\varepsilon^2)
 \end{gathered}
\end{equation}
for some \(c,C>0\). To impose the volume constraint exactly, put
\[
 s_\varepsilon=\left(\frac{V}{|U_\varepsilon|}\right)^{1/n}
    =1+O(\varepsilon^2),\qquad
 \Omega_\varepsilon=s_\varepsilon U_\varepsilon .
\]
The asymmetry is unchanged. To keep the tension fixed in this
normalisation, observe that for every \(s>0\) and every such domain \(U\),
\begin{equation}\label{eq:dilate}
 \min\{s^{-4},s^{-2}\}
 \le\frac{\lambda_1(sU;\tau)}{\lambda_1(U;\tau)}
 \le\max\{s^{-4},s^{-2}\}.
\end{equation}
Indeed, given a nonzero mean-zero \(v\in H^2(U)\), put \(u(x)=v(x/s)\)
on \(sU\). Its Rayleigh quotient is
\[
 \frac{\energy_{sU,\tau}(u,u)}{\int_{sU}u^2\plateMeasure}
 =\frac{s^{-4}\int_U|D^2v|^2\plateMeasure+s^{-2}\tau\int_U|\nabla v|^2\plateMeasure}
        {\int_U v^2\plateMeasure}.
\]
Both terms in the numerator are nonnegative. Taking the infimum over
all such \(v\) gives \eqref{eq:dilate}. Thus \(\lambda_1(\Omega_\varepsilon;\tau)
=\lambda+O(\varepsilon^2)\). Theorem~\ref{thm:chasman} and the ordering
of the eigenvalues now yield
\[
 0\le\deficit_\tau(\Omega_\varepsilon)
 \le n\left(\frac{\lambda}{\lambda_1(\Omega_\varepsilon;\tau)}
       -1\right)=O(\varepsilon^2).
\]
For \(0<p<2\), division by \(\asym(\Omega_\varepsilon)^p\) gives a
quotient tending to zero. For prescribed radius \(R\) and tension
\(\tau\), one applies this construction at tension \(R^2\tau\) on
the unit ball and dilates the domains by \(R\), using \eqref{eq:scale}.
\end{proof}

\begin{proof}[Proof of Corollary~\ref{cor:short}]
The sequence \(1/\lambda_j(\Omega;\tau)\) is nonincreasing.
For \(m\le n\), their first \(m\) terms have mean at least that of the
first \(n\). The claim follows from \eqref{eq:stability}.
\end{proof}

\clearpage
\section{Spectral stability and geometric constants of Banach spaces}\label{sec:geometry}

James \cite{James} introduced uniform nonsquareness in his study of
reflexivity. Gao \cite{Gao} quantified this property using the lengths
of the diagonals of a parallelogram spanned by two unit vectors.
Following Gao and Lau \cite[p.~102]{GL}, the James constant of a real
Banach space $X$ with unit sphere $S_X$ is defined by
\[
 J(X)=\sup_{x,y\in S_X}\min\{\|x+y\|,\|x-y\|\}.
\]
Another classical geometric constant, the von Neumann--Jordan constant,
was introduced by Clarkson \cite{Clarkson} and is defined by
\[
 \CN(X)=\sup_{\substack{x,y\in X\\(x,y)\ne(0,0)}}
 \frac{\|x+y\|^2+\|x-y\|^2}{2(\|x\|^2+\|y\|^2)}.
\]
For every real Banach space $X$ of dimension at least two, we have
\[
 1\le\frac{J(X)^2}{2}\le\CN(X)\le2.
\]
In particular, if $X$ is a Hilbert space of dimension at least two,
the parallelogram identity gives
\[
 J(X)=\sqrt2,\qquad \CN(X)=1.
\]
The James constant, the von Neumann--Jordan constant and related
geometric constants have found a variety of applications in functional
analysis \cite{KMT}. For further discussion and some interesting results
on geometric constants, we refer the reader to \cite{LWB}.

In this section we study the relationship between these two geometric
constants and the harmonic mean of free plate eigenvalues. We associate
a Lorentz sequence space with the centred second moments of $\Omega$
and ask how small the deficit \eqref{eq:deficit} can be when either
constant is prescribed. We keep $|\Omega|=V=|B|$, where $B$ is the unit
ball. For a ball of radius $R$, we apply the results to $R^{-1}\Omega$
with tension $R^2\tau$, as in \eqref{eq:scale}.

Let $x_c=V^{-1}\int_\Omega x\plateMeasure$ and let $s_1\ge\cdots\ge s_n>0$ be
the eigenvalues of the normalised inertia matrix
\[
 \Ibody_\Omega=\frac{n+2}{V}\int_\Omega
             (x-x_c)(x-x_c)^\top\plateMeasure .
\]
In particular, $\Ibody_B=I$. On $\RR^n$ consider the norm
\begin{equation}\label{eq:space}
 \|v\|_{E_\Omega}^2
 =\frac{n+2}{V}\max_{(u_i)}\sum_{i=1}^n v_i^2
     \int_\Omega|\langle x-x_c,u_i\rangle|^2\plateMeasure
 =\sum_{i=1}^n s_i(v_i^*)^2 ,
\end{equation}
where $(u_i)$ runs over orthonormal bases and $v^*$ is the decreasing
rearrangement of the absolute coordinates. In an eigenbasis of
$\Ibody_\Omega$, the squared entries of an orthogonal change of basis
form a doubly stochastic matrix. In particular, each sum of $k$ diagonal
entries of $\Ibody_\Omega$ in the new basis is bounded by $\sum_{i=1}^k s_i$. Summation by parts and the
ordered eigenbasis give the second equality. Thus $E_\Omega$ is the
finite Lorentz sequence space $d^{(n)}(s,2)$.

For the James and von Neumann--Jordan constants of two-dimensional
Lorentz sequence spaces, see Kato and Maligranda \cite{KM}. We write
\[
 \geom_J(\Omega)=\frac{J(E_\Omega)^2}{2},\qquad
 \geom_{\mathrm{NJ}}(\Omega)=\CN(E_\Omega).
\]
Both quantities belong to $[1,2)$ and equal $1$ when $\Ibody_\Omega$
is a scalar matrix. In each minimisation problem we fix one of the two
functions $\geom_J$ and $\geom_{\mathrm{NJ}}$ and denote it by $\geom$.
For $1\le u<2$ put
\begin{equation}\label{eq:Phi}
 \begin{gathered}
 q=\frac{u}{2-u},\qquad h_n=\lfloor n/2\rfloor,\qquad
 P_m(q)=\left(1+\frac mn(q-1)\right)q^{-m/n},\\
 \Phi_n(u)=\min\{P_1(q),P_{h_n}(q)\},\qquad
 \mathcal G_n(u)=n(\Phi_n(u)-1).
 \end{gathered}
\end{equation}
The second moment excess and its determinant normalisation are
\[
 \loss(\Omega)=\plateTrace\Ibody_\Omega-n,\qquad
 g=(\det\Ibody_\Omega)^{1/n},\qquad
 T_\Omega=g^{1/2}\Ibody_\Omega^{-1/2}.
\]
Let $\plateA_{\rm iso}=\asym(T_\Omega(\Omega-x_c))$. The map $T_\Omega$ has
determinant one and makes the second moments equal in all directions.

\begin{theorem}\label{thm:inertia}
For either choice of $\geom$, every domain of Theorem~\ref{thm:chasman}
in the above normalisation satisfies
\begin{equation}\label{eq:geombound}
 \loss(\Omega)\ge
 \mathcal G_n(\geom(\Omega))+
 \frac{n+2}{2n}\Phi_n(\geom(\Omega))\plateA_{\rm iso}^2 .
\end{equation}
For all $\tau>0$ one has
\begin{equation}\label{eq:tension}
 \plateD\ge\max\left\{\frac1{96},\
       \frac{Vb^2}{(n+2)(a+tV/n)}\right\}\loss(\Omega).
\end{equation}
In particular, for $a_2^*=1/76896$ and $a_n^*=1/192$ if $n\ge3$,
\begin{equation}\label{eq:combined}
 \plateD\ge\frac15\plateA^2+a_n^*\,\mathcal G_n(\geom(\Omega)).
\end{equation}
Equality in \eqref{eq:combined} holds precisely on balls.
\end{theorem}

\begin{theorem}\label{thm:minimum}
Fix $n\ge2$ and $1\le u<2$. Write $\mathcal C_u$ for the class of
bounded connected Lipschitz domains of volume $V$ with $\geom(\Omega)=u$.
Then
\begin{equation}\label{eq:limitmin}
 \lim_{\tau\downarrow0}\ \inf_{\Omega\in\mathcal C_u}\deficit_\tau(\Omega)
 =\min_{\Omega\in\mathcal C_u}\lim_{\tau\downarrow0}\deficit_\tau(\Omega)
 =\mathcal G_n(u).
\end{equation}
At $u=1$ the minimisers of the limiting functional are balls.
For $u>1$ they are, up to rigid motions, the ellipsoids with squared
semiaxes
\begin{equation}\label{eq:axes}
 \underbrace{q^{1-m/n},\ldots,q^{1-m/n}}_{m},\qquad
 \underbrace{q^{-m/n},\ldots,q^{-m/n}}_{n-m},
 \qquad m\in\{1,h_n\},\quad P_m(q)=\Phi_n(u).
\end{equation}
For $n\ge4$ the minimising index changes once, from $1$ to $h_n$,
as $u$ increases from $1$ to $2$. Both choices occur at the transition.
\end{theorem}

We next determine the best quadratic coefficient for each of the two
constants, allowing the domain to vary with the tension.

\begin{theorem}\label{thm:bestpower}
Let $n\ge2$ and let $\geom$ be either $\geom_J$ or $\geom_{\mathrm{NJ}}$.
Then
\begin{equation}\label{eq:optimalrate}
 \inf_{\substack{|\Omega|=V\\\geom(\Omega)>1}}
 \frac{\deficit_\tau(\Omega)}{(\geom(\Omega)-1)^2}
 =\frac{2(n-1)}{n}+O_n(\tau)\qquad(\tau\downarrow0).
\end{equation}
For every fixed bounded connected Lipschitz domain of volume $V$,
\begin{equation}\label{eq:bestlimit}
 \lim_{\tau\downarrow0}\deficit_\tau(\Omega)
 \ge \frac{2(n-1)}{n}\,(\geom(\Omega)-1)^2 .
\end{equation}
The coefficient in \eqref{eq:bestlimit} is optimal, and equality holds
precisely for balls. For every fixed $\tau>0$, the least exponent $p>0$
for which $\deficit_\tau(\Omega)\ge c(\geom(\Omega)-1)^p$ holds with
some $c>0$ independent of $\Omega$ is $2$, even among ellipsoids.
\end{theorem}

For $1<u<2$ we leave open whether the infimum over $\mathcal C_u$
is attained at any given positive tension.

We first express $\CN(E_\Omega)$ in terms of the partial sums of the
inertia eigenvalues. The same calculation identifies the cases in
which $J(E_\Omega)^2/2$ attains this value.

\begin{lemma}\label{cnj}
For $E=d^{(n)}(s,2)$, set $W_k=\sum_{i=1}^k s_i$, $W_0=0$ and $F_k=W_{\lfloor k/2\rfloor}+W_{\lceil k/2\rceil}-W_k$.
Then
\[
 \CN(E)=1+\max_{2\le k\le n}\frac{F_k}{W_k},\qquad 1\le J(E)^2/2\le\CN(E)<2.
\]
\end{lemma}
\begin{proof}
Set $u=(x+y)/\sqrt2$, $v=(x-y)/\sqrt2$, so $z_i=x_i^2+y_i^2=u_i^2+v_i^2$.
The two permutations $(p_i),(q_i)$ of the weights that maximise the weighted
sums for $u$ and $v$ give
\[
 \|u\|_E^2+\|v\|_E^2
 \le\sum_i\max\{p_i,q_i\}z_i
 \le\sum_{i=1}^n s_{\lceil i/2\rceil}z_i^* .
\]
Indeed the ordered maxima are bounded by the first $n$ weights of a list
containing two copies of each $s_i$. Using the same permutation for $x,y$
that sorts $z$ gives $\|x\|_E^2+\|y\|_E^2\ge\sum_is_i z_i^*$.
Writing $z^*$ as a nonnegative sum of initial-segment indicators bounds the
ratio by the largest ratio of partial sums. Conversely, take $x$ equal to one
on the first $k$ coordinates and zero elsewhere. Let $y$ agree on
$\lfloor k/2\rfloor$ of them and change sign on the rest of that support.
This gives exactly $1+F_k/W_k$. For even $k$ the two output norms are equal, so the same value is a lower bound for $J(E)^2/2$.
In particular $k=2$ gives $J(E)^2/2\ge 2s_1/(s_1+s_2)\ge1$.
The upper bound by $\CN(E)$ follows from the definitions, and each
partial sum ratio is strictly less than two.
\end{proof}

\begin{proposition}\label{prop:agreement}
Let $E=d^{(n)}(s,2)$ be a real Lorentz sequence space with
$n\ge2$ and $s_1\ge\cdots\ge s_n>0$. Then
\[
 \frac{J(E)^2}{2}=\CN(E)
 \quad\Longleftrightarrow\quad
 \max_{1\le m\le\lfloor n/2\rfloor}\frac{2W_m}{W_{2m}}=\CN(E).
\]
In particular, $J(E)^2/2=\CN(E)$ whenever $n$ is even.
\end{proposition}
\begin{proof}
For even $k=2m$, the ratio $1+F_k/W_k$ in Lemma~\ref{cnj} is
$2W_m/W_{2m}$. If such an index attains the maximum, the sign
vectors in the proof of that lemma give the desired equality.

Set $B_k=W_{\lfloor k/2\rfloor}+W_{\lceil k/2\rceil}$ and
$C=\CN(E)$. If an odd $k=2m+1<n$ satisfies $B_k=CW_k$, comparison
with its neighbours gives
\[
 C s_k\le B_k-B_{k-1}=s_{m+1}=B_{k+1}-B_k\le C s_{k+1}.
\]
Since $s_k\ge s_{k+1}$, both neighbours also maximise the ratio.
If no even index maximises it, then $n$ is odd and is the unique
maximiser. In this case $C>1$ and the weights are nonconstant.

Suppose in this last case that $J(E)^2/2=C$. Compactness gives a
maximising unit pair $x,y$. The two norms $\|x+y\|$ and $\|x-y\|$
must coincide, and every inequality in the proof of Lemma~\ref{cnj}
must be an equality. Uniqueness of the maximising index forces
$z_i=x_i^2+y_i^2$ to be constant, by the decomposition of $z^*$
into initial segments. Hence for every permutation $\pi$,
\[
 \sum_i s_{\pi(i)}x_i^2+\sum_i s_{\pi(i)}y_i^2
 =\|x\|^2+\|y\|^2.
\]
Each sum must separately attain its maximum. Exchanging two distinct
weights at any two positions shows that the $x_i^2$ are all equal,
and likewise the $y_i^2$. The unit norms make the two common values
equal. The vectors $x+y$ and $x-y$ therefore have complementary
supports with equal nonzero coordinate magnitudes. Since $n$ is odd
and all weights are positive, their norms differ, a contradiction.
\end{proof}

For example, let $n=3$ and $s=(1,1,r)$ with $0<r<1$. The ratios
in Lemma~\ref{cnj} are $1$ and $3/(2+r)$, so Proposition~\ref{prop:agreement}
gives
\[
 \frac{J(E)^2}{2}<\CN(E)=\frac{3}{2+r}.
\]
Scaling the weights by $r^{-1/3}$ leaves both constants unchanged
and gives weights of product one. These are the squared semiaxes of
an ellipsoid $\Omega$ of volume $V$ with $\geom_J(\Omega)<\geom_{\mathrm{NJ}}(\Omega)$.
Thus the two constraints in \eqref{eq:limitmin} can give different
admissible classes.

\begin{lemma}\label{lem:weights}
Let $s_1\ge\cdots\ge s_n>0$, $\bar s=n^{-1}\sum_i s_i$ and
$g=(\prod_i s_i)^{1/n}$. For $E=d^{(n)}(s,2)$,
\begin{equation}\label{eq:AMGM}
 \frac{\bar s}{g}\ge\Phi_n(\CN(E))\ge\Phi_n(J(E)^2/2).
\end{equation}
For either invariant $u$, equality between $\bar s/g$ and $\Phi_n(u)$
holds precisely when the weights are a common multiple of
\eqref{eq:axes}, including constant weights for $u=1$.
\end{lemma}
\begin{proof}
For $q>1$ the function $P_m$ is strictly increasing in $q$, as follows
by logarithmic differentiation. So $\Phi_n$ is strictly increasing.
It suffices to prove the first bound and check both constants at its
extremisers. For $u=\CN(E)=1$ use the arithmetic--geometric mean
inequality. Let $u>1$, $\eta=u-1$, $\alpha=1-\eta$ and $\beta=1+\eta$.
Then $q=\beta/\alpha$. Choose an index $k$ attaining the maximum in
Lemma~\ref{cnj} and put $m=\lfloor k/2\rfloor$.

If $k=2m$, the average of the first $m$ weights is $q$ times the
average of the next $m$, hence at least $q$ times the average of all
the remaining weights. Applying the arithmetic--geometric mean
inequality in the two groups of sizes $m,n-m$ gives
$\bar s/g\ge P_m(q)$. Equality requires constant weights within each
group and ratio $q$ between the groups.

We show that the odd case gives a strict inequality. Let $k=2m+1$
and $l=n-m-1\ge m$. The maximising identity reads
$\alpha W_m=\eta s_{m+1}+\beta\sum_{i=m+2}^{2m+1}s_i$, so
\[
 \alpha W_m-\eta s_{m+1}-
 \frac{m\beta}{l}\sum_{i=m+2}^n s_i\ge0 .
\]
Set $v=2\eta(l+1)/(n\alpha\beta)$, so $0<v\alpha<1$. Subtract
$v$ times the left side from $\sum_i s_i$ and apply the
arithmetic--geometric mean inequality to the resulting positive terms.
This yields
\[
 (\bar s/g)^n\ge(1-v\alpha)^m(1+v\eta)(1+vm\beta/l)^l .
\]
The last two factors together exceed $(1+vm\beta/(l+1))^{l+1}$.
In fact, put $z=vm\beta/(l+vm\beta)$. After division by
$(1+vm\beta/l)^{l+1}$, the required comparison is
\[
 1-z+\frac{\eta lz}{m\beta}>
 1-z+\frac{lz^2}{2(l+1)}
 \ge\left(1-\frac z{l+1}\right)^{l+1}.
\]
The right inequality follows from the second order Taylor bound.
The strict inequality follows from
\[
 z=\frac{2\eta(l+1)}{n\alpha l/m+2\eta(l+1)}
 <\frac{2\eta(l+1)}{m\beta},
\]
since the denominator is at least $2m+1+\eta>m\beta$.
Substitution gives
$(1-v\alpha)^m(1+vm\beta/(l+1))^{l+1}=P_m(q)^n$.

For fixed $q>1$, $\log(1+x(q-1))-x\log q$ is strictly concave in
$x$. Thus the minimum over $x=m/n$ is attained only at the endpoints
$1/n,h_n/n$. Conversely, take $m$ high weights and $n-m$ low weights
in ratio $q$. For any prefix of length $k$ the first $\lfloor k/2\rfloor$
entries have sum at most $q$ times that of the last
$\lfloor k/2\rfloor$ entries of the prefix. The middle entry, if present,
only increases the denominator of $F_k/W_k$. Hence $F_k/W_k\le\eta$.
The even index $2m$ attains equality for both constants by the sign
vectors of Lemma~\ref{cnj}. This proves the equality assertions.
\end{proof}

\begin{proof}[Proof of the transition in Theorem~\ref{thm:minimum}]
For $n\ge4$ write $a_0=1/n$, $b_0=h_n/n$ and $y=q-1$.
The derivative of $\log(P_{h_n}/P_1)$ with respect to $\log q$ is
\[
 (b_0-a_0)\frac{y(1-a_0-b_0-a_0 b_0 y)}
 {(1+a_0 y)(1+b_0 y)} .
\]
The logarithm starts at zero, increases strictly, then decreases
strictly to $-\infty$. It has exactly one zero for $q>1$.
\end{proof}

We now apply Lemma~\ref{lem:weights} to the inertia matrix of $\Omega$.
The map $T_\Omega$ separates the contribution of its eigenvalues from
the asymmetry of the transformed domain.

\begin{proof}[Proof of \eqref{eq:geombound}]
For $\Omega'=T_\Omega(\Omega-x_c)$ one has $\Ibody_{\Omega'}=gI$ and
the centroid is zero. Put $\delta'=|B\setminus\Omega'|/V$. Comparing
the inner and outer differences with shells of the same volumes gives
\begin{align*}
 n(g-1)
 &=\frac{n+2}{V}\left(\int_{\Omega'}|x|^2\plateMeasure-\int_B|x|^2\plateMeasure\right)\\
 &\ge(n+2)\int_0^{\delta'}
       \big[(1+y)^{2/n}-(1-y)^{2/n}\big]\,dy\\
 &\ge\frac{2(n+2)}n(\delta')^2\ge\frac{n+2}{2n}\plateA_{\rm iso}^2.
\end{align*}
The penultimate step follows by convexity of $r^{2/n-1}$, which gives
a lower bound $4/n$ for the derivative of the bracket. In particular
$g\ge1$, and $g=1$ holds exactly for ellipsoids. Indeed $\delta'=0$
forces $\Omega'=B$, using the Lipschitz assumption. Conversely, a
volume-preserving linear image of $B$ has $g=1$. Now apply
Lemma~\ref{lem:weights} to $n\bar s=n+\loss(\Omega)$.
\end{proof}

\begin{proof}[Proof of \eqref{eq:tension} and \eqref{eq:combined}]
All radial distances below use the centre fixed in \eqref{eq:center}.
It need not coincide with $x_c$. Minimality of the second moment about
$x_c$ gives
\begin{equation}\label{eq:centroid}
 \frac{\loss(\Omega)}{n+2}
 \le \frac1V\int_{\Omega\triangle B}|s^2-1|\plateMeasure .
\end{equation}
On $G$ use $1-\rho^2\ge b(1-s^2)$, and on $O$ use
$\rho^2-1=b^2(s^2-1)+2bD(s-1)$. Thus
$\plateTrace H\ge b^2 V\loss(\Omega)/(n+2)$.
Taking $p=0$ in \eqref{trace} and using \eqref{eq:ritz} proves the
second bound in \eqref{eq:tension}.

For a uniform estimate we first use the centred coordinate functions,
as in Chasman \cite[Lemma~3.4]{chasmthesis}. Their energy and mass
matrices are $\tau V I$ and
$V\Ibody_\Omega/(n+2)$, respectively. Since $\ell\ge n+1$ by \eqref{m},
\[
 \plateD+n\ge\frac{\ell}{n+2}(n+\loss(\Omega)),
 \qquad \loss(\Omega)\le\tfrac43\plateD+1.
\]
This proves the desired bound for $\plateD\ge1/80$. Also
$n\lambda a\ge(n-1)dV$ by integrating \eqref{eq:direction}
on $B$, since $T(s)\ge T(1)\ge d$ there. Thus
$a+tV/n\le V/(n-1)$. When $b\ge1/2$ the second bound in
\eqref{eq:tension} is at least $\loss(\Omega)/16$.

It remains to consider $b<1/2$ and $\plateD<1/80$. Put
\[
 M_i=V^{-1}\int_G(1-s^2)\plateMeasure,\qquad
 M_o=V^{-1}\int_O(1-s^{-2})\plateMeasure.
\]
Since $\rho^2-1\ge2b(s-1)\ge b(1-s^{-2})$ on $O$,
$\plateTrace H\ge bV(M_i+M_o)$. In \eqref{trace} choose
\[
 p=\min\{1/4,cD(L_b M_i+M_o)\}.
\]
As $nt\ge nD/(n+2)\ge1/4$ and $G_p>3$, the fraction $F_p$ in
\eqref{trace} is at least $2/3$. Hence $p\le3\plateD/[2(n-1)]<3/160$,
so the cap is inactive and $F_p\ge 1-4p/3\ge39/40$. In dimension two the planar estimate in the proof of
Theorem~\ref{thm:stability} gives $c\ge4/5$. In dimensions $n\ge3$,
\eqref{m} gives $c\ge n/(n+1)\ge3/4$. Thus $c\ge3/4$ in all
dimensions. Using $L_b\ge1-2b/3$ we obtain
\begin{equation}\label{eq:radcost}
 \frac{\plateD}{n-1}\ge
 \left[b+\frac{117}{160}(1-b)(1-2b/3)\right](M_i+M_o)
 \ge\frac{13}{20}(M_i+M_o).
\end{equation}
Indeed, the bracket exceeds $13/20$ by
$(78b^2-35b+13)/160>0$.
Thus the volume fraction $\xi$ of $\Omega$ with $s>2$ satisfies
$\xi\le4M_o/3\le1/39$.

To control the second moment at large distances use the $H^2(\Omega)$
function
\[
 U(s)=\begin{cases}
  0 & s\le2,\\
  (s-2)^2/2 & 2<s<3,\\
  s-5/2 & s\ge3 .
 \end{cases}
\]
By \eqref{eq:balance}, $\tau\ge3(n-1)$. Almost everywhere on $s>2$,
\[
 |\nabla U|^2+|D^2U|^2/\tau
 \le 1+\frac{1+(n-1)/4}{3(n-1)}\le\frac{17}{12}.
\]
Moreover $\lambda_1(\Omega;\tau)/\tau\ge\ell/(n+\plateD)\ge1$.
Writing $\bar U=V^{-1}\int_\Omega U\plateMeasure$, use
$\int_\Omega(U-\bar U)^2\plateMeasure\ge(1-\xi)\int_\Omega U^2\plateMeasure$
and the variational inequality for $U-\bar U$ to obtain
\[
 \frac1V\int_\Omega U^2\plateMeasure
 \le\frac{17\xi}{12(1-\xi)}
 \le\frac{17}{12}\frac43\frac{39}{38}M_o\le2M_o .
\]
For every $s\ge1$,
\[
 s^2-1\le\tfrac{19}2(1-s^{-2})+3U(s)^2 .
\]
For $s\le3$ this follows from $s^2\le9$, and for $s\ge3$ use
$s^2-1-3(s-5/2)^2\le67/8<(19/2)(8/9)$.
By \eqref{eq:centroid} and \eqref{eq:radcost},
\[
 \loss(\Omega)\le(n+2)(M_i+\tfrac{31}2 M_o)
 \le 4\cdot\frac{31}2\cdot\frac{20}{13}\plateD\le96\plateD .
\]
Finally, in the plane take the convex combination of the bound
$\plateD\ge(0.801/4)\plateA^2$ with weight $800/801$ and $\plateD\ge\loss/96$
with weight $1/801$. In higher dimensions take equal weights on
$\plateD\ge0.4185\,\plateA^2$ and $\plateD\ge\loss/96$. This proves
\eqref{eq:combined} by \eqref{eq:geombound}, with strict inequality
away from balls.
\end{proof}

\begin{proof}[Completion of the proof of Theorem~\ref{thm:minimum}]
We first take the limit on a fixed domain, then use \eqref{eq:tension}
to pass to the infimum over $\mathcal C_u$. On each fixed domain we have
\begin{equation}\label{eq:affinelimit}
 \lim_{\tau\downarrow0}\frac{\lambda_j(\Omega;\tau)}{\tau}
 =\frac{n+2}{s_j}\quad(1\le j\le n),\qquad
 \lim_{\tau\downarrow0}\deficit_\tau(\Omega)=\loss(\Omega).
\end{equation}
Indeed, the trial space of centred affine functions gives the upper
bounds for the scaled eigenvalues. Along any sequence tending to zero
take $L^2$-orthonormal eigenfunctions for the first $n$ positive
eigenvalues. The gradient norms stay bounded and the Hessians tend to
zero in $L^2$ by the upper bounds. After passing to a subsequence, the
eigenfunctions converge in $H^1$ to orthonormal centred affine functions
by compactness and connectedness. For $j\le n$ the gradient Rayleigh
quotient of every linear combination of the first $j$ limits is bounded
above by the subsequential limit of $\lambda_j/\tau$. Applying min--max
in the affine space gives the opposite inequality. The ball has all
$s_j=1$, proving \eqref{eq:affinelimit}.

By \eqref{eq:geombound}, the limiting functional is at least
$\mathcal G_n(u)$. Equality requires $g=1$ and equality in
Lemma~\ref{lem:weights}. This forces an ellipsoid with the squared
semiaxes in \eqref{eq:axes}. Conversely those ellipsoids have determinant
one for their inertia matrix and realise both prescribed invariants,
so they attain the bound. The case $u=1$ follows as well.

To pass to the infimum, \eqref{eq:balance} gives $D=O(\tau)$ at fixed
$n$. On $[0,1]$ we have $0\le\rho(s)-s\le D(1-s)$ by concavity at $1$.
Thus $a\to V/(n+2)$, $b\to1$ and $t\to0$, the last assertion following
from $d=\tau(1-b^2)-(n-3)D^2$ and $\ell\ge n+1$. The second coefficient
in \eqref{eq:tension} tends to one independently of the domain. This
proves the lower limit in \eqref{eq:limitmin}. Testing a single extremal
ellipsoid in \eqref{eq:affinelimit} proves the upper limit.
\end{proof}

The same argument gives compactness of minimising sequences in measure.
If $\tau_j\downarrow0$, $\Omega_j\in\mathcal C_u$ and
$\deficit_{\tau_j}(\Omega_j)\to\mathcal G_n(u)$, then
$\loss(\Omega_j)\to\mathcal G_n(u)$ and $g_j\to1$.
Translate to the centroids and rotate the principal axes to the
coordinate axes. The inertia eigenvalues are bounded above by the
trace and away from zero by the product bound. A subsequence converges
to weights realising equality in Lemma~\ref{lem:weights}, since the
norms in \eqref{eq:space} converge uniformly on the Euclidean sphere
and both constants are continuous under this convergence. The shell
estimate in the proof of \eqref{eq:geombound} gives
$|T_{\Omega_j}(\Omega_j-x_{c,j})\triangle B|\to0$ in these coordinates.
The inverse maps converge and preserve volume. Thus the corresponding
subsequence converges in symmetric difference to a minimising ellipsoid.

To determine the sharp coefficient in Theorem~\ref{thm:bestpower},
we must also allow $u$ to approach $1$ as $\tau$ tends to zero.
Since $\mathcal G_n(1)=0$, we need a relative estimate for the
constrained infimum in \eqref{eq:limitmin}.

\begin{theorem}\label{thm:rate}
For each $1<u_0<2$ there exist $C,\tau_0>0$, depending only on $n,u_0$,
such that for $0<\tau\le\tau_0$ and $1\le u\le u_0$,
\begin{equation}\label{eq:rate}
 (1-C\tau)\mathcal G_n(u)
 \le \inf_{\Omega\in\mathcal C_u}\deficit_\tau(\Omega)
 \le (1+C\tau)\mathcal G_n(u).
\end{equation}
The lower estimate holds on all of $[1,2)$ with constants depending
only on $n$.
\end{theorem}
\begin{proof}
The proof of \eqref{eq:limitmin} gives
$b=1+O_n(\tau)$, $a=V/(n+2)+O_n(\tau)$ and $t=O_n(\tau)$.
Thus the lower estimate follows from \eqref{eq:tension}.

For the upper estimate let $z=\log q$, take $m=1$ or $h_n$, and
write $\Omega_m(z)$ for the ellipsoid in \eqref{eq:axes}. Set
$h_i=(1-m/n)z/2$ for $i\le m$ and $h_i=-mz/(2n)$ otherwise.
After pullback by $\operatorname{diag}(e^{h_i})$ the mass is unchanged.
On the mean-zero subspace of $H^2(B)$ the energy is $A_z+\tau B_z$,
with quadratic forms
\[
 A_z(v)=\int_B\sum_{i,j}e^{-2(h_i+h_j)}|\partial_{ij}v|^2\plateMeasure,
 \qquad B_z(v)=\int_B\sum_i e^{-2h_i}|\partial_i v|^2\plateMeasure .
\]
We claim that $F_m(\tau,z)=\deficit_\tau(\Omega_m(z))$ extends real
analytically to a neighbourhood of $\{0\}\times[0,\log(u_0/(2-u_0))]$.

Indeed, split the form domain as $P\oplus W$, where $P$ consists of
linear functions and $W$ is their $L^2$-orthogonal complement in
the form domain. On $W$, $A_z$ is coercive in $H^2$, uniformly for
$z$ in compact intervals. Otherwise compactness in $H^1$ would give
an affine limit in $W$ of a sequence with unit $H^2$ norm and Hessians
tending to zero, a contradiction. For a mean-zero load $f\in L^2(B)$,
solve $(A_z+\tau B_z)v=\tau f$ in the weak sense. Divide just the
$P$-equations by $\tau$. The resulting system is
\[
 \begin{pmatrix}
 B_{PP}& B_{PW}\\
 \tau B_{WP}& A_{WW}+\tau B_{WW}
 \end{pmatrix}
 \binom{v_P}{v_W}=\binom{f_P}{\tau f_W},
\]
where the subscripts denote form blocks with values in the corresponding
duals. At $\tau=0$ the diagonal blocks are invertible and the system
is triangular. Analytic inversion and compact embedding therefore give
an analytic compact operator $f\mapsto v$ on mean-zero $L^2$. At zero
its rank is $n$ and its positive eigenvalues are
$e^{2h_i}/(n+2)$. For positive $\tau$ its eigenvalues are the scaled
reciprocals $\tau/\lambda_j(\Omega_m(z);\tau)$.

The sum $S_m(\tau,z)$ in the isolated cluster of these $n$ eigenvalues
is analytic by the contour projection formula \cite[Chapter~VII]{Kato}.
The gap from zero at $\tau=0$ is uniform on the stated compact interval,
so for small positive $\tau$ these are the largest $n$ eigenvalues.
By the ball multiplicity,
\[
 F_m(\tau,z)=n\frac{S_m(\tau,z)}{S_m(\tau,0)}-n .
\]
This proves the claim and gives $F_m(0,z)=n(P_m(e^z)-1)$.

For every sufficiently small $\tau\ge0$ the function $F_m(\tau,\cdot)$
has a minimum of zero at $z=0$ by Theorem~\ref{thm:chasman} and
\eqref{eq:affinelimit}. The ellipsoids are defined for negative $z$ as
well. Both the constant and the linear term in $z$ therefore vanish.
Bounding $\partial_\tau\partial_z^2 F_m$ on a compact rectangle gives
\[
 |F_m(\tau,z)-F_m(0,z)|\le C_1\tau z^2 .
\]
On the same $z$-interval, $F_m(0,z)\ge C_2 z^2$ for some $C_2>0$,
since its second derivative at zero is $m(n-m)/n$ and it is positive
for $z>0$. Choosing the minimising index $m$ in \eqref{eq:Phi} proves
\eqref{eq:rate}.
\end{proof}

\begin{proof}[Proof of Theorem~\ref{thm:bestpower}]
It remains to compute the quadratic term of $\mathcal G_n$ at $1$
and to show that it gives a lower bound on the whole interval $[1,2)$.
Put $\eta=u-1$, $x=m/n\le1/2$ and $a_1=1-2x$. Then
\[
 \log P_m(q)
 =\log(1-a_1\eta)-x\log(1+\eta)-(1-x)\log(1-\eta).
\]
The even coefficients of degree $k$ are $(1-a_1^k)/k$, and the odd
ones are $(a_1-a_1^k)/k$. All are nonnegative, giving
$P_m(q)-1\ge2x(1-x)\eta^2$, strictly for $\eta>0$.
Since $x(1-x)$ is increasing on $[1/n,1/2]$, we obtain
\[
 \mathcal G_n(1+\eta)\ge\frac{2(n-1)}{n}\eta^2,\qquad
 \mathcal G_n(1+\eta)=\frac{2(n-1)}{n}\eta^2+O_n(\eta^3)
 \quad(\eta\downarrow0).
\]
Taking $m=1$ gives the upper estimate in the expansion.
Theorem~\ref{thm:minimum} now gives \eqref{eq:bestlimit} and sharpness.
The inequality is strict for $\eta>0$. At $\eta=0$ equality holds
only on balls by Theorem~\ref{thm:minimum}.

For \eqref{eq:optimalrate}, divide the lower estimate in
Theorem~\ref{thm:rate} by $(u-1)^2$ and take the infimum over $1<u<2$.
For the reverse bound fix $u_0=3/2$, divide the upper estimate in
\eqref{eq:rate} by $(u-1)^2$ and let $u\downarrow1$.

Finally, at any fixed $\tau>0$ take $\Omega_1(z)$ with $z\downarrow0$.
Then $\geom(\Omega_1(z))-1=\tanh(z/2)$. The forms above are coercive on
the mean-zero space for fixed positive $\tau$, and the isolated first
positive cluster has multiplicity $n$ at $z=0$ by
\cite[Theorem~3]{ChasmanModes}. The same analytic projection argument
and minimality at zero give $F_1(\tau,z)=O(z^2)$, which excludes every
smaller power.
The lower bound at power two follows from \eqref{eq:tension},
\eqref{eq:geombound} and the estimate for $\mathcal G_n$ above.
\end{proof}

\par\medskip
\noindent\begin{minipage}{\linewidth}
\begin{commonremark}
The same family of ellipsoids is asymptotically extremal for both
constants. For the ellipsoid $\Omega_1(z)$ with one long axis, we have
\[
 \geom_J(\Omega_1(z))=\geom_{\mathrm{NJ}}(\Omega_1(z))
 =1+\tanh(z/2),\qquad z>0,
\]
by taking $k=2$ in Lemma~\ref{cnj} and using Lemma~\ref{lem:weights}.
The proof of Theorem~\ref{thm:rate} gives
$F_1(\tau,z)=F_1(0,z)+O_n(\tau z^2)$. Since
$F_1(0,z)=(n-1)z^2/(2n)+O_n(z^3)$, for either choice of $\geom$ we have
\[
 \frac{\deficit_\tau(\Omega_1(z))}{(\geom(\Omega_1(z))-1)^2}
 =\frac{2(n-1)}{n}+O_n(z+\tau)
 \qquad (z,\tau\downarrow0).
\]
This explains why the two constraints give the same limiting coefficient
even in odd dimensions, where their values can differ.
\end{commonremark}
\end{minipage}\par

We can express Theorem~\ref{thm:minimum} directly in terms of the
harmonic mean in Chasman's conjecture. Since $H_n(B;\tau)=\lambda_1(B;\tau)$,
\[
 \frac{H_n(\Omega;\tau)}{H_n(B;\tau)}
 =\frac{n}{n+\deficit_\tau(\Omega)}.
\]
The right-hand side decreases with the deficit. Thus \eqref{eq:limitmin}
and \eqref{eq:Phi} give, for $1\le u<2$,
\begin{equation}\label{eq:harmonicprofile}
 \lim_{\tau\downarrow0}\sup_{\Omega\in\mathcal C_u}
 \frac{H_n(\Omega;\tau)}{H_n(B;\tau)}
 =\max_{\Omega\in\mathcal C_u}\lim_{\tau\downarrow0}
 \frac{H_n(\Omega;\tau)}{H_n(B;\tau)}
 =\frac{1}{\Phi_n(u)} .
\end{equation}

\begin{example}[The planar case]\label{ex:disk}
Let $n=2$ and let $B$ be the unit disk. By Lemma~\ref{cnj} and
Proposition~\ref{prop:agreement}, the two constraints coincide and
\[
 u=\frac{J(E_\Omega)^2}{2}=\CN(E_\Omega)
   =\frac{2s_1}{s_1+s_2}.
\]
In this case $\mathcal G_2(u)=2\bigl(1/\sqrt{u(2-u)}-1\bigr)$.
The sharp limiting ratio in \eqref{eq:harmonicprofile} is therefore
$\sqrt{u(2-u)}$. To see the equality condition directly, use
\eqref{eq:affinelimit} to write
\[
 \lim_{\tau\downarrow0}\frac{H_2(\Omega;\tau)}{H_2(B;\tau)}
 =\frac{2}{s_1+s_2}
 =\frac{\sqrt{u(2-u)}}{\sqrt{s_1s_2}}
 \le \sqrt{u(2-u)} .
\]
Indeed, $\sqrt{s_1s_2}\ge1$ by the proof of \eqref{eq:geombound},
with equality precisely for ellipses. Their semiaxes $a_1\ge a_2>0$
satisfy $a_1a_2=1$ and $a_1/a_2=\sqrt{u/(2-u)}$.

In particular, if $J(E_\Omega)=4/\sqrt5$, then $\CN(E_\Omega)=8/5$ and
\begin{equation}\label{eq:fourfifths}
 \lim_{\tau\downarrow0}\frac{H_2(\Omega;\tau)}{H_2(B;\tau)}
 \le \frac45 .
\end{equation}
The sharp limiting ratio is therefore $80\%$. Equality in
\eqref{eq:fourfifths} holds, up to rigid motions, precisely for the ellipse
\[
 \frac{x_1^2}{2}+2x_2^2<1,
\]
whose semiaxes $\sqrt2$ and $1/\sqrt2$ are in the ratio $2:1$.
\end{example}

In dimension four the optimal ellipsoid can have either one or two
long axes. Put $v=q^{1/4}$. The crossing equation
$P_1(q)=P_2(q)$ reduces to $(v-1)^2(v^3-v-2)=0$. If $v_*>1$
is the root of the cubic, the transition occurs at
\[
 u_*=\frac{2v_*^4}{1+v_*^4}=1.685403\ldots,\qquad
 J_*=\sqrt{2u_*}=1.835975\ldots .
\]
Below this value, for $1<u<u_*$, the minimising ellipsoid in
\eqref{eq:limitmin} has one long axis. Above it, two axes are long.

This comparison between the two ellipsoids persists locally at positive
tension. In any dimension $n\ge4$ let $z_*>0$ be the crossing in the
variable $z=\log q$. The derivative calculation following
Lemma~\ref{lem:weights} gives
$\partial_z(F_{h_n}-F_1)(0,z_*)<0$. The analytic implicit function
theorem gives a unique crossing $z_*(\tau)=z_*+O_n(\tau)$ in a fixed
neighbourhood of $z_*$ for all sufficiently small positive $\tau$.
On opposite sides of this curve the two ellipsoids have opposite
orderings of their harmonic means. This local statement compares
only the two prescribed families.

The optimal coefficient in Theorem~\ref{thm:bestpower} concerns the
geometric constants of $E_\Omega$. The best global coefficient of
$\asym(\Omega)^2$ alone in \eqref{eq:stability} remains undetermined.

\medskip
\noindent\textbf{Use of artificial intelligence in the proofs.}
OpenAI's ChatGPT contributed to the development of the mathematical proofs in this paper.

\clearpage
\pdfbookmark[1]{References}{bibliography}
\begingroup
\fontsize{10.4}{13.2}\selectfont

\endgroup
\end{document}